\documentclass[11pt,leqno]{amsart}

\usepackage{amsmath,amsthm,amsfonts,amssymb}
\usepackage{mathtools}
\usepackage{graphicx}
\usepackage{enumitem}
\usepackage[english]{babel}
\usepackage[margin=1.15in]{geometry}
\usepackage{xcolor}

\usepackage[colorlinks=true,allcolors=black,linkcolor=purple]{hyperref}
\usepackage[capitalise,nameinlink,noabbrev]{cleveref}

\newcommand{\Tg}{\mathsf{T}_{\bullet}}
\newcommand{\Ig}{{\sf I}}   

\newcommand{\rist}{\operatorname{rist}}
\newcommand{\scl}{\operatorname{scl}}
\DeclareMathOperator{\Aut}{Aut}
\newcommand{\T}{\mathcal{T}}

\theoremstyle{plain}
\newtheorem{theorem}{Theorem}[section]
\newtheorem{lemma}[theorem]{Lemma}
\newtheorem{proposition}[theorem]{Proposition}
\newtheorem{corollary}[theorem]{Corollary}
\newtheorem{question}[theorem]{Question}

\crefname{thmx}{Theorem}{Theorems}
\Crefname{thmx}{Theorem}{Theorems}

\theoremstyle{definition}

\newtheorem{example}[theorem]{Example}

\theoremstyle{remark}

\numberwithin{equation}{section}
\setlist[enumerate,1]{label=\upshape(\roman*)}
\usepackage{thmtools,thm-restate}
\definecolor{MarialauraPurple}{RGB}{128,0,128}
\definecolor{MikelBlue}{RGB}{0,0,255}

\newcommand{\R}{\mathbb{R}}
\newcommand{\Z}{\mathbb{Z}}

\title{Generalized torsion in amenable groups}
\author[M.\,E. Garciarena]{Mikel Eguzki Garciarena}
\address{Mikel Eguzki Garciarena: Heinrich Heine University D\"usseldorf, Faculty of Mathematics and Natural Sciences, Mathematical Institute, Universit\"atsstr. 1, 40225 D\"usseldorf, Germany.}
\email{mikel.eguzki.garciarena.perez@hhu.de}
 
\author[M. Noce]{Marialaura Noce}
\address{Marialaura Noce: Dipartimento di Informatica, Universit\`a di Salerno, 84084 Fisciano, Italy}
\email{mnoce@unisa.it}


\begin{document}

\begin{abstract}
An element $g$ of a group $G$ is a generalized torsion element if a nonempty product of conjugates of $g$ equals the identity. Let $N$ be the normal closure of $g$ in $G$. We prove that if $N$ is finitely generated and amenable, then $g$ has this property if and only if its image in $G/N'$ does. It follows that a finitely generated amenable just-infinite group $G$ is either infinite cyclic or a generalized torsion group. Moreover, every finite-index subgroup of $G$ is a generalized torsion group if and only if $G$ is not virtually abelian. For each finite-index subgroup $H$ of a finitely generated amenable branch group, we show that an element of $H$ is generalized torsion in $H$ exactly when its image in $H/H'$ has finite order. This criterion also holds for groups abstractly commensurable with finite direct products of such branch groups. 
\end{abstract}

\maketitle

\section{Introduction}\label{sec:introduction}
An element $g$ of a group $G$ is a \emph{generalized torsion element} if there exist $n\geq 1$ and $x_1,\ldots,x_n\in G$ such that
\[
g^{x_1}g^{x_2}\cdots g^{x_n}=1,
\]
where $g^x=x^{-1}gx$. We write $\Tg(G)$ for the set of these elements, and we call $G$ a \emph{generalized torsion group} if $\Tg(G)=G$. Every torsion element is a generalized torsion element. For abelian groups the converse is immediate, and the same equality holds for nilpotent groups and for FC-groups~\cite{BSS24}. However, the converse fails in general. Consider, for example, the torsion-free Klein bottle group $\langle a,t\mid a^t=a^{-1}\rangle$, where the element $a$ has infinite order and satisfies $aa^t=1$.

\vspace{8pt}

An important source of interest in generalized torsion is its connection with orderability. Indeed, if a group $G$ admits a total order invariant under both left and right multiplication, that is, if $G$ is \emph{bi-orderable}, then all conjugates of a nonidentity element have the same sign, and no nonempty product of these conjugates can equal the identity. Thus bi-orderable groups have no nontrivial generalized torsion elements \cite{MR77,CR16}.  Although the converse fails in general, the relationship between generalized torsion and bi-orderability has motivated extensive work on knot and $3$-manifold groups \cite{NR16,MT17,IMT19}. In particular, Motegi and Teragaito conjectured that the fundamental group of a $3$-manifold is bi-orderable if and only if it has no nontrivial generalized torsion elements \cite[Conjecture~1.1]{MT17}. Cai and Clay have since disproved this conjecture by constructing a closed, connected $3$-manifold whose fundamental group has no nontrivial generalized torsion elements but is not bi-orderable \cite{CC25}. Thus generalized torsion remains an important obstruction to bi-orderability, but its absence does not guarantee that a group is bi-orderable.

\vspace{8pt}

From an algebraic perspective, a natural question is how the structure of a group $G$ determines its generalized torsion elements. Write $G'=[G,G]$ and set
\[
\Ig(G)=\{g\in G\mid g^m\in G'\text{ for some }m\geq 1\}.
\]
This is the inverse image of the torsion subgroup of the abelianization $G/G'$, so it is a characteristic subgroup of $G$. Passing a generalized torsion relation to the abelianization gives the necessary condition $\Tg(G)\subseteq \Ig(G)$. Bastos and Mendon\c{c}a proved that equality holds for finitely generated virtually abelian groups~\cite{BM25}. In particular, such a group is a generalized torsion group if and only if its abelianization is finite. 

\vspace{8pt}

We consider this question for amenable groups. Under what conditions on such a group $G$ does the equality $\Tg(G)=\Ig(G)$ hold? Recall that a group is \emph{amenable} if it admits a left-invariant mean on the space of bounded real-valued functions on the group~\cite{vN29}. We refer to~\cite{Jus22} for a modern account. The integral Heisenberg group $H$ shows that amenability alone does not imply $\Tg(H)=\Ig(H)$. Indeed, the commutator $z=[x,y]$ of its standard generators belongs to $H'\subseteq \Ig(H)$. Since $z$ is central and has infinite order, every product of $r\geq 1$ conjugates of $z$ is equal to $z^r\neq 1$. Hence $z\notin \Tg(H)$.

\vspace{8pt}

Our approach is to consider the normal closure $N=\langle g\rangle^G$ of a single element $g\in G$. In the quotient $G/N'$, the conjugates of $gN'$ commute, while $G$ still acts on $N/N'$ by conjugation. Our first result shows that, when $N$ is finitely generated and amenable, generalized torsion of $g$ can be detected in this quotient. 
\begin{restatable}{thmx}{theoremA}\label{thm:A}
Let $G$ be a group and let $g\in G$. Suppose that the normal closure $N=\langle g\rangle^G$ of $g$ in $G$ is finitely generated and amenable. Then
\[
g\in \Tg(G)\iff gN'\in \Tg(G/N').
\]
\end{restatable}

\cref{thm:A} is way to reduce the problem. All conjugates of $gN'$ lie in the abelian group $N/N'$, so, writing $N/N'$ additively, $gN'\in\Tg(G/N')$ if and only if $0$ is a nonempty sum of elements of the $G$-orbit of $gN'$ in the $G$-module $N/N'$. A non-commutative problem thus becomes a problem about an abelian group with a group action. \cref{ex:fg-needed} shows that finite generation of $N$ cannot be replaced by finite generation of $G$, and the Heisenberg group above shows that amenability alone does not give $\Tg(G)=\Ig(G)$.

Suppose now that $G$ is finitely generated and amenable, and that $N=\langle g\rangle^G$ has finite index in $G$. Then $N$ is finitely generated and amenable. Moreover, $N/N'$ is an abelian subgroup of finite index in $G/N'$, so the criterion of Bastos and Mendon\c{c}a~\cite{BM25} applies to $G/N'$. Since $N'\leq G'$, the abelianization of $G/N'$ is naturally isomorphic to $G/G'$. It follows from \cref{thm:A} that
\[
g\in\Tg(G) \iff g\in\Ig(G).
\]

\vspace{8pt}

This applies in particular to just-infinite groups. Recall that an infinite group is \emph{just-infinite} if each of its nontrivial normal subgroups has finite index. Thus the normal closure of every nonidentity element has finite index. If the group is nonabelian, its derived subgroup also has finite index, and we obtain the following result.
\begin{restatable}{thmx}{theoremB}\label{thm:B}
A finitely generated amenable just-infinite group is either infinite cyclic or a generalized torsion group.
\end{restatable}

\cref{thm:B} covers groups of very different nature: just-infinite branch groups, virtually abelian groups, such as the infinite dihedral group, and infinite simple groups. In particular, every element of a finitely generated infinite simple amenable group, such as those constructed by Juschenko and Monod~\cite{JM13}, is a generalized torsion element.

The conclusion that $G$ is a generalized torsion group need not pass to its subgroups of finite index. For example, the infinite dihedral group is a generalized torsion group, whereas its infinite cyclic subgroup of index two has no nontrivial generalized torsion elements. For branch groups we can describe the generalized torsion elements in every subgroup of finite index.
\begin{restatable}{thmx}{theoremC}\label{thm:C}
Let $G$ be a finitely generated amenable branch group. For every finite-index subgroup $H\leq G$,
\[
\Tg(H)=\Ig(H).
\]
In particular, $H$ is a generalized torsion group if and only if its abelianization is finite. If $G$ is also just-infinite, then every finite-index subgroup of $G$ is a generalized torsion group.
\end{restatable}

Note that here the conjugators in the generalized torsion relation are in $H$. \cref{thm:C} extends the theorem of Bastos and Mendon\c{c}a from virtually abelian groups to a much larger class, and shows that, for these groups, generalized torsion is completely determined by the abelianization, which is a computable invariant. Its last assertion is part of a more general dichotomy for just-infinite groups.

\begin{restatable}{thmx}{theoremJI}\label{thm:just-infinite}
Let $G$ be a finitely generated amenable just-infinite group. Then $G$ is not virtually abelian if and only if every subgroup of finite index in $G$ is a generalized torsion group.
\end{restatable}

Virtually abelian groups are exactly where this fails, as the infinite dihedral group and its infinite cyclic subgroup of index two show. The proof combines \cref{thm:B}, \cref{thm:C} and the classification of just-infinite groups into branch groups and groups commensurable with a power of a simple or hereditarily just-infinite group.

In the 1969 edition of the \emph{Kourovka Notebook}, Gorchakov asked whether there exists a finitely generated torsion-free group all of whose elements are generalized torsion \cite[Problem~3.11]{Kourovka}. Goryushkin answered this question affirmatively in 1973. The same entry records an example due to Churkin. In his example, $\Tg(G)=G$, while $G$ contains a subgroup $N\cong\mathbb{Z}^3$ of index four. Since $N$ is torsion-free abelian, $\Tg(N)=\{1\}$. In \cref{GGS_question} we show, using \cref{thm:C}, that the group in Gorchakov's question can be chosen so that $\Tg(H)=H$ for every subgroup $H$ of finite index. This is impossible for an infinite finitely generated virtually abelian group, such as Churkin's example, since such a group always contains a free abelian subgroup of finite index. By \cref{thm:just-infinite}, among finitely generated amenable just-infinite groups this is the only obstruction.

The abelianization criterion also extends to groups abstractly commensurable with finite direct products of branch groups. Recall that two groups are \emph{abstractly commensurable} if they contain isomorphic subgroups of finite index.

\begin{restatable}{thmx}{theoremD}\label{thm:D}
Let $\Gamma$ be abstractly commensurable with a finite direct product of finitely generated amenable branch groups. Then
\[
\Tg(\Gamma)=\Ig(\Gamma).
\]
In particular, $\Gamma$ is a generalized torsion group if and only if its abelianization is finite.
\end{restatable}

The paper is organized as follows. \cref{sec:preliminaries} collects the required facts about generalized torsion, amenability and branch groups. In \cref{sec:amenable just-infinite} we prove \cref{thm:A} and \cref{thm:B}. \cref{sec:amenable branch} treats finite-index subgroups of amenable branch groups and proves \cref{thm:C}, \cref{thm:just-infinite} and \cref{thm:D}. We conclude with the question of whether amenability can be dropped for branch groups, and relate it to a problem of Schesler on stable commutator length.

\bigskip



\subsection*{Acknowledgements}
We thank Raimundo Bastos, Alejandra Garrido,  Benjamin Klopsch, and Antonio Tortora for their thoughtful suggestions, which helped us improve this paper.

\subsection*{Use of large language models}
All mathematical ideas presented in this paper were developed by the authors. We used large language models to explore the literature and check bibliographic details. Prior to posting this preprint, we also used frontier large language models publicly available as of 7~December~2026 to review the manuscript for possible errors. None of the models identified any substantive issues.

\section{Preliminaries}\label{sec:preliminaries}
\subsection{Generalized torsion} Let $G$ be a group. An element $g\in G$ is a \emph{generalized torsion element} in $G$ if there exist an integer $n\geq 1$ and elements $x_1,\ldots,x_n\in G$ such that
\[
g^{x_1}\cdots g^{x_n}=1.
\]
We write $\Tg(G)$ for the set of all these elements. We say that $G$ is \emph{generalized torsion group} if $\Tg(G)=G$. 

Let $\mathsf{T}(G)$ denote the set of torsion elements of $G$. Every torsion element is a generalized torsion element, so $\mathsf{T}(G)\subseteq\Tg(G)$, with equality achieved when $G$ is abelian.
For $g\in G$, let
\begin{equation}\label{eq. semigroup}
    S_G(g)= \bigl\{g^{x_1}\cdots g^{x_n}\mid n\geq 1,\ x_1,\ldots,x_n\in G\bigr\}
\end{equation}
be the subsemigroup generated by the conjugates of $g$ and note that 
\begin{equation}\label{eq. semigroup gen. torsion}
    1\in S_G(g) \Longleftrightarrow g\in \Tg(G).
\end{equation}
Recall that
\[
\Ig(G)=\{g\in G \mid g^m\in G' \text{ for some $m\geq1$}\}=\pi^{-1}(\Tg(G/G'))
\]
where $\pi:G\to G/G'$ is the quotient map. Each automorphism of $G$ induces an automorphism of $G/G'$ preserving its torsion subgroup. Hence $\Ig(G)$ is characteristic in $G$.

We recall the following properties of generalized torsion elements that appear in \cite{BM25}.
\begin{lemma}[{\cite[Proposition~2.1]{BM25}}]\label{Lemma. Gen.Tor. in Group hom.}
Let $\varphi:G\to K$ be a group homomorphism. Then
\[
\varphi(\Tg(G))\subseteq\Tg(K).
\]
\end{lemma}
Applying this lemma to $\pi:G\to G/G'$ gives $\Tg(G)\subseteq \Ig(G)$, since generalized torsion in an abelian group is just torsion.
\begin{lemma}[{\cite[Theorem 1.1]{BM25}}]\label{thm:bastos}
Let $G$ be a finitely generated virtually abelian group. Then
\[
\Tg(G)=\Ig(G).
\]
Equivalently, for every $g\in G$, $g\in \Tg(G)$ if and only if $gG'$ has finite order in $G/G'$.
\end{lemma}

The following elementary lemma follows from the definition of $\Tg(G)$, $\Ig(G)$ and the homomorphism property recorded in \cref{Lemma. Gen.Tor. in Group hom.}.
\begin{lemma}\label{lem:Tg-and-Ig-direct-product} Let $G_1$ and $G_2$ be groups. Then
\[
\Tg(G_1\times G_2)=\Tg(G_1)\times \Tg(G_2).
\]
Consequently, if $\Tg(G_1)=\Ig(G_1)$ and $\Tg(G_2)=\Ig(G_2)$, then 
\[
\Tg(G_1\times G_2)=\Ig(G_1\times G_2).
\]
\end{lemma}
\begin{proof}
The first inclusion follows by applying \cref{Lemma. Gen.Tor. in Group hom.} to the two projections. Conversely, let $g_1\in\Tg(G_1)$ and $g_2\in\Tg(G_2)$, say $g_1^{x_1}\cdots g_1^{x_r}=1$ and $g_2^{y_1}\cdots g_2^{y_s}=1$. Repeating the first relation $s$ times and the second $r$ times, we obtain sequences $a_1,\ldots,a_{rs}\in G_1$ and $b_1,\ldots,b_{rs}\in G_2$ with $g_1^{a_1}\cdots g_1^{a_{rs}}=1$ and $g_2^{b_1}\cdots g_2^{b_{rs}}=1$. Hence
\[
(g_1,g_2)^{(a_1,b_1)}\cdots(g_1,g_2)^{(a_{rs},b_{rs})}=1,
\]
so $(g_1,g_2)\in\Tg(G_1\times G_2)$. Finally, $(G_1\times G_2)'=G_1'\times G_2'$, so $\Ig(G_1\times G_2)=\Ig(G_1)\times\Ig(G_2)$, and the second assertion follows.
\end{proof}

\subsection{Amenable groups}
A group $G$ is \emph{amenable} if it admits a left-invariant mean, that is, a positive linear functional
\[
M:\ell^\infty(G,\R)\longrightarrow\R
\]
such that $M(\mathbf{1})=1$ and, for every $F\in\ell^\infty(G,\R)$ and every $g\in G$,
\[
M_x F(gx)=M_x F(x).
\]
Here $\ell^\infty(G,\R)$ is the space of bounded real-valued functions on $G$, $\mathbf{1}$ is the constant function with value $1$, and $M_x F(x)$ denotes the application of $M$ to the function $x\mapsto F(x)$.

We use this formulation of amenability because it is particularly convenient for the  argument in the proof of \cref{lem:key}, where a left-invariant mean is used to construct a nonzero homomorphism to $\R$.

Examples of amenable groups include finite groups and solvable groups, in particular abelian groups. In what follows, we will use in particular the following standard lemma.

\begin{lemma}\label{lemma: subgroup amenable}
Every subgroup of an amenable group is amenable.
\end{lemma}
Since non-abelian free groups are not amenable, this also implies that any group containing a non-abelian free subgroup is non-amenable.

We next record a lemma that will be useful in our study of
generalized torsion in amenable groups, compare the proof of the theorem of Witte Morris~\cite{WM06} and the theory of conjugation-invariant partial orders of Eliashberg and Polterovich~\cite{EP00}; see also \cite[Theorem~4.8]{CSC02}. We include the proof for completeness.
\begin{lemma}\label{lem:key} Let $H$ be a finitely generated amenable group and let $P\subseteq H$ be a nonempty conjugation-invariant subsemigroup. Suppose that $1\not\in P$ and that $P$ generates $H$. Then there is a nonzero homomorphism $\varphi:H\rightarrow \R$ such that $\varphi(P)\subseteq [0,\infty)$. 
\end{lemma}
\begin{proof}
Set $P_0=P\cup\{1\}$. For $x,y\in H$ define $x\leq y$ if and only if
\[
x^{-1}y\in P_0.
\]
We claim that this is a partial order invariant under both left and right multiplication. Reflexivity follows from $1\in P_0$. If $x\leq y$ and $y\leq z$, then
\[
x^{-1}z=(x^{-1}y)(y^{-1}z)\in P_0,
\]
since $P_0$ is closed under multiplication. Thus the relation is transitive. If $x\leq y$ and $y\leq x$ with $x\neq y$, then both $x^{-1}y$ and $y^{-1}x$ belong to $P$, so
\[
1=(x^{-1}y)(y^{-1}x)\in P,
\]
which is a contradiction. This proves antisymmetry. Finally, suppose that $x\leq y$ and let $h\in H$. Then
\[
(hx)^{-1}(hy)=x^{-1}y\in P_0,
\]
so $hx\leq hy$. Moreover,
\[
(xh)^{-1}(yh)=(x^{-1}y)^h\in P_0,
\]
because $P$ is conjugation-invariant. Hence $xh\leq yh$, proving invariance under right multiplication.

Since $H$ is finitely generated and $P$ generates $H$, choose $s_1,\ldots,s_d\in P$ such that $H=\langle s_1,\ldots,s_d\rangle$ (each of finitely many generators of $H$ is a word in finitely many elements of $P^{\pm1}$), and set $u=s_1\cdots s_d$.
We claim that, for every $i$,
\[
u^{-1}\leq s_i^{-1}\leq 1\leq s_i\leq u.
\]
Indeed, fix $i$ and write
\[
A=s_1\cdots s_{i-1}, \qquad B=s_{i+1}\cdots s_d.
\]
Since $A,B\in P_0$, we have $1\leq A$ and $1\leq B$. Multiplying $1\leq A$ on the right by $s_i$ gives
\[
s_i\leq As_i.
\]
Likewise, multiplying $1\leq B$ on the left by $As_i$ gives
\[
As_i\leq As_iB=u.
\]
Thus $1\leq s_i\leq u$, where the first inequality follows from $s_i\in P$. Finally, multiplying $s_i\leq u$ on the left by $u^{-1}$ and on the right by $s_i^{-1}$ yields $u^{-1}\leq s_i^{-1}$. Similarly, $1\leq s_i$ implies $s_i^{-1}\leq 1$, completing the claimed chain of inequalities.  Furthermore, if $a\leq b$ and $c\leq d$, invariance under right and left multiplication gives
\[
ac\leq bc\leq bd,
\]
so $ac\leq bd$ by transitivity. Consequently, if $w=t_1\cdots t_m$ is a word of length $m$ in the alphabet $\{s_1^{\pm1},\ldots,s_d^{\pm1}\}$, then the inequalities
$u^{-1}\leq t_j\leq u$ imply, by repeated application of this observation, that
\[
u^{-m}\leq w\leq u^m.
\]

Since $u\in P$ and $1\not\in P$, we have $1<u$, so the powers of $u$ are strictly increasing. Now, for each $x\in H$, choose $m\geq 0$ such that $u^{-m}\leq x\leq u^m$ and note that the set $\{n\in\Z\mid x\leq u^n\}$ is nonempty and bounded below by $-m$. Indeed, if $x\leq u^n$ with $n<-m$, then $u^{-m}\leq u^n$, so $1\leq u^{k}$ with $k=n+m<0$; multiplying by $u^{-k}$ gives $u^{-k}\leq 1$, while $1\leq u^{-k}$ because $u^{-k}\in P$. By antisymmetry $u^{-k}=1\in P$, a contradiction. So we may define
\begin{align*}
	f:H &\longrightarrow \R,\\
	x &\longmapsto \min\{n\in\Z\mid x\leq u^n\}.
\end{align*}

Note that the function $f$ is monotone. Indeed, if $x\leq y$, then $x\leq y\leq u^{f(y)}$, so the minimality of $f(x)$ gives $f(x)\leq f(y)$. Moreover, since $u^mx\leq u^n$ if and only if $x\leq u^{n-m}$, we have, for every $m\in\Z$ and $x\in H$,
\begin{equation}\label{eq:f-translation}
	f(u^mx)=m+f(x).
\end{equation}
For each $h\in H$, define $d_h:H\to\R$ by
\[
d_h(x):=f(hx)-f(x)
\]
for every $x\in H$. Choose an integer $m\geq 0$ such that $u^{-m}\leq h\leq u^m$. For every $x\in H$, right multiplication by $x$ gives $u^{-m}x\leq hx\leq u^mx$. By monotonicity of $f$ and \eqref{eq:f-translation},
\[
-m+f(x)=f(u^{-m}x)\leq f(hx)\leq f(u^mx)=m+f(x).
\]
Subtracting $f(x)$, we obtain
\[
-m\leq d_h(x)\leq m.
\]
Since each $d_h$ is bounded, it belongs to $\ell^\infty(H,\R)$. Amenability of $H$ provides a left-invariant mean $M$ on this space, so we may define
\[
\varphi:H\longrightarrow\R, \qquad \varphi(h):=M_x d_h(x).
\]
We claim that $\varphi$ is the desired nonzero homomorphism satisfying $\varphi(P)\subseteq[0,\infty)$.

First, let $h,k\in H$. For every $x\in H$, we have
\begin{align*}
	d_{hk}(x)
	&=f(hkx)-f(x)\\
	&=\bigl(f(hkx)-f(kx)\bigr)+\bigl(f(kx)-f(x)\bigr)\\
	&=d_h(kx)+d_k(x).
\end{align*}
By linearity of $M$, it follows that
\[
\varphi(hk) = M_x d_{hk}(x) = M_x d_h(kx)+M_x d_k(x).
\]
Since $M$ is left-invariant, $M_x d_h(kx)=M_x d_h(x)$. Therefore
\[
\varphi(hk) = M_x d_h(x)+M_x d_k(x) = \varphi(h)+\varphi(k),
\]
so $\varphi$ is a group homomorphism.

Second, \eqref{eq:f-translation} gives, for every $x\in H$,
\[
d_u(x)=f(ux)-f(x)=1.
\]
Thus $\varphi(u)=M(\mathbf{1})=1$, so $\varphi$ is nonzero.

Finally, if $h\in P$, then $1\leq h$, so multiplying on
the right by any $x\in H$ gives $x\leq hx$. Since $f$ is
monotone,
\[
d_h(x)=f(hx)-f(x)\geq 0.
\]
Positivity of $M$ therefore gives $\varphi(h)=M_x d_h(x)\geq 0$.
Hence $\varphi(P)\subseteq[0,\infty)$.
\end{proof}

\subsection{Branch groups} Let $\T$ be a spherically homogeneous rooted tree, so that, for each $n\geq 0$, all vertices at level $n$ have the same finite number $m_n\geq 2$ of children. We write $L_n$ for the set of vertices in the $n$-th level of $\T$ and $\T_v$ for the subtree rooted at the vertex $v$, consisting of $v$ and its descendants.

We denote by $\Aut(\T)$ the group of automorphisms of $\T$, that is, the group, under composition, of all bijections of its vertices that preserve incidence and fix the root.

Let $G\leq\Aut(\T)$. The \emph{rigid stabilizer} of a vertex $v$ is
\[
\rist_G(v) = \{g\in G\mid g(w)=w \text{ for every vertex } w\not\in \T_v\}.
\]
For $X\subseteq L_n$, we write
\[
\rist_G(X) = \prod_{v\in X}\rist_G(v).
\]
In particular,
\[
\rist_G(n) := \rist_G(L_n)
\]
is called the \emph{rigid stabilizer of the $n$-th level}. Conjugation by $G$ permutes its factors, so $\rist_G(n)$ is normal in $G$. Moreover, for every $X\subseteq L_n$,
\[
\rist_G(n)= \rist_G(X)\times \rist_G(L_n\setminus X)
\]
and taking derived subgroups gives $\rist_G(n)'= \rist_G(X)'\times \rist_G(L_n\setminus X)'$.

We say that $G$ is \emph{branch} if it acts transitively on each $L_n$ and
\[
[G:\rist_G(n)]<\infty
\]
for every $n\geq 0$.

We recall the following properties of branch groups.

\begin{lemma}[{\cite[Lemma~2.2]{GW14}}]\label{lem:rigid-not-virtually-soluble}
Let $G$ be a branch group acting on $\T$. Then $G$ has no non-trivial abelian subgroups $K$ satisfying $K\trianglelefteq K^G \trianglelefteq G$, here $K^G$ denotes the normal closure of $K$ in $G$. Moreover, the following assertions hold:
\begin{enumerate}
\item $\rist_G(v)$ is not virtually soluble, for each vertex $v$ in $\T$;
\item if $H\leq G$ has finite index, its only virtually soluble normal subgroup is the trivial subgroup.
\end{enumerate}
\end{lemma}

The following theorem of Grigorchuk describes the nontrivial normal subgroups of a branch group.

\begin{theorem}[{\cite[Theorem~6.8]{CLB23}}]\label{thm:branch-normal-subgroups}
Let $G$ be a branch group acting on $\T$. If $1\neq N\trianglelefteq G$,
then
\[
\rist_G(n)'\leq N
\]
for some $n\geq 0$. Consequently, $G/N$ is virtually abelian.
\end{theorem}

\begin{theorem}[{\cite[Corollary~A.5]{CLB23}}]\label{thm:Dominik-finite-generation}
Let $G$ be a finitely generated branch group acting on $\T$. Then every normal subgroup of $G$ is finitely generated.
\end{theorem}

\begin{theorem}[{\cite[Theorem~1.2]{GW14}}]\label{thm:GW-normal-subgroups}
Let $G$ be a branch group acting on a rooted tree $\T$, let $H\leq G$ have finite index, and let $N\trianglelefteq H$. For every sufficiently large $n$, there exists a union $X$ of $H$-orbits in $L_n$ such that
\[
N\cap\rist_G(n)' =\rist_G(X)'.
\]
\end{theorem}

The following lemma is a consequence of Francoeur’s finite-generation theorem \cite[Corollary A.5]{CLB23} and the description of normal subgroups of finite-index subgroups of branch groups due to Garrido and Wilson \cite[Theorem~1.2 and Lemma~2.2]{GW14}. We include the proof for completeness.

\begin{lemma}\label{lem: Alejandra}
Let $G$ be a branch group,  let $H\leq G$ have finite index, and let $N\trianglelefteq H$. Then there exists $K\trianglelefteq H$ such that 
\[
N\cap K=N'
\]
and $H/K$ is virtually abelian. Furthermore, 
\begin{enumerate}
    \item if $G$ is finitely generated, then $N$ is finitely generated;
    \item if $G$ is just-infinite, then $N/N'$ is finite.
\end{enumerate}
\end{lemma}
\begin{proof}
By applying \cref{thm:GW-normal-subgroups} to $N'\trianglelefteq H$, there exist a level $n$ and a union $X$ of $H$-orbits in that level such that,
\begin{equation}\label{eq-ristX}
    N'\cap \rist_G(n)'=\rist_G(X)'.
\end{equation}
Set $Y=L_n\setminus X$. Since both $L_n$ and $X$ are $H$-invariant, $Y$ is $H$-invariant and $J=N\cap \rist_G(Y)'$ is normal in $H$. Furthermore, using \eqref{eq-ristX}
\[
J'\leq N'\cap \rist_G(Y)'\leq (N'\cap \rist_G(n)')\cap\rist_G(Y)' \leq \rist_G(X)'\cap \rist_G(Y)'=1.
\]
In particular, $J$ is an abelian normal subgroup of $H$ and \cref{lem:rigid-not-virtually-soluble}(ii) shows that $J$ is trivial.

Rigid stabilizers of distinct vertices in the same level have disjoint supports, so
\[
\rist_G(n)'=\rist_G(X)'\times\rist_G(Y)'.
\]
Since $\rist_G(X)'\leq N'\leq N$ and $J=N\cap\rist_G(Y)'=1$, Dedekind's modular law gives 
\[
N\cap \rist_G(n)'=\rist_G(X)'.
\]
Set $K=N'(H\cap \rist_G(n)')$. Both factors are normal in $H$, so $K\trianglelefteq H$, and since $N'\leq N$, Dedekind's modular law gives
\[
N\cap K=N'(N\cap H\cap \rist_G(n)')=N'\rist_G(X)'=N'.
\]
Moreover $H/K$ is a quotient of $H/(H\cap \rist_G(n)')$ which embeds in $G/\rist_G(n)'$. Since $G$ is branch $\rist_G(n)$ has finite index in $G$. Thus $\rist_G(n)/\rist_G(n)'$ is an abelian subgroup of finite index in $G/\rist_G(n)'$. Consequently, $H/K$ is virtually abelian, proving the first claim.

Now suppose that $G$ is just-infinite. By \cref{lem:rigid-not-virtually-soluble}, each rigid vertex stabilizer is not virtually soluble. In particular, $\rist_G(n)'$ is nontrivial. Since it is normal in $G$, just-infiniteness implies that it has finite index in $G$. Consequently $G/\rist_G(n)'$, and hence $H/K$ is finite. Since
\[
N/N'\cong NK/K\leq H/K,
\]
the group $N/N'$ is finite.

Now suppose that $G$ is finitely generated. Since $\rist_G(n)'$ is normal in $G$, by \cref{thm:Dominik-finite-generation} it is finitely generated. Its direct factor $\rist_G(X)'$ is therefore also finitely generated.

Furthermore, $G/\rist_G(n)'$ is finitely generated and virtually abelian, since $\rist_G(n)/\rist_G(n)'$ is an abelian subgroup of finite index. Every subgroup of a finitely generated virtually abelian group is finitely generated. In particular, 
\[
N/\rist_G(X)'\cong N\rist_G(n)'/\rist_G(n)'
\]
is finitely generated. Since $\rist_G(X)'$ is also finitely generated, it follows that $N$ is finitely generated.
\end{proof}

\section{Generalized torsion and amenable normal closures}\label{sec:amenable just-infinite}
In this section we prove \cref{thm:A} and some first consequences. The idea is to apply \cref{lem:key} to the subsemigroup $S_G(g)$ generated by the conjugates of $g$: if $g$ is not a generalized torsion element, then $1\notin S_G(g)$, and amenability of $N=\langle g\rangle^G$ yields a nonzero homomorphism $N\to\R$ that is non-negative on $S_G(g)$ and vanishes on $N'$. A generalized torsion relation for $gN'$ in $G/N'$ then forces this homomorphism to vanish on every conjugate of $g$, which is a contradiction. We then show by an example that finite generation of $N$ cannot be replaced by finite generation of $G$. Finally, when $N$ has finite index in $G$, the quotient $G/N'$ is virtually abelian, so \cref{thm:A} and the theorem of Bastos and Mendon\c{c}a  give \cref{prop:finite-index}, from which \cref{thm:B} follows.

\theoremA*
\begin{proof}
Since $N'$ is characteristic in $N$ and $N\trianglelefteq G$, we have $N'\trianglelefteq G$.

For the forward implication, we apply \cref{Lemma. Gen.Tor. in Group hom.} to the quotient homomorphism $G\to G/N'$. Explicitly, suppose that
$g\in\Tg(G)$. Then there exist $x_1,\ldots,x_r\in G$, with $r\geq1$, such that
\[
  g^{x_1}\cdots g^{x_r}=1.
\]
Passing to the quotient $G/N'$, we obtain
\[
  (gN')^{x_1N'}\cdots(gN')^{x_rN'}=N'.
\]
This is a product of conjugates of $gN'$ equal to the identity of $G/N'$, so $gN'\in\Tg(G/N')$.

Conversely, suppose that $gN'\in\Tg(G/N')$ but $g\not\in\Tg(G)$. Then $S_G(g)$ in \eqref{eq. semigroup} is nonempty, invariant under conjugation by $G$, and generates $N$. By \eqref{eq. semigroup gen. torsion}, $1\not\in S_G(g)$. Since $N$ is finitely generated and amenable, by \cref{lem:key} there exists a nonzero homomorphism $\varphi\colon N\to\R$ such that
\begin{equation}\label{eq:positive}
  \varphi(S_G(g))\subseteq[0,\infty).
\end{equation}
Moreover, since $\R$ is abelian, $\varphi(N')=0$. Indeed, $N'=\langle [a,b]\mid a,b\in N\rangle$ and 
\[
\varphi([a,b])=\varphi(a^{-1}b^{-1}ab)
=-\varphi(a)-\varphi(b)+\varphi(a)+\varphi(b)=0.
\]
Since $gN'\in \Tg(G/N')$, there exist $x_1,\dots,x_r\in G$ such that
\[
  w=g^{x_1}\cdots g^{x_r}\in N'.
\]
Using again that $N'\trianglelefteq G$ and that $\varphi(N')=0$, for every $z\in G$,
\[
  \varphi(w^{z})=\varphi(g^{x_1z})+\cdots+ \varphi(g^{x_rz})=0.
\]
Each $g^{x_iz}$ lies in $ S_G(g)$, so by \eqref{eq:positive} every term of the expression above is non-negative. In particular $\varphi(g^{x_1z})=0$ for all $z\in G$. Since $\{x_1z\mid z\in G\}=G$, this gives $\varphi(g^{x})=0$ for every $x\in G$. As $N=\langle g^{x}\mid x\in G\rangle$, it follows that $\varphi(h)=0$ for all $h\in N$, contradicting the fact that $\varphi\colon N\to\R$ is non-zero.

Hence $1\in S_G(g)$, that is, $g\in \Tg(G)$.
\end{proof}

The following example shows that the finite generation of the normal closure $N=\langle g\rangle^G$ in \cref{thm:A} cannot be replaced by finite generation of the group $G$.

\begin{example}\label{ex:fg-needed}
Let $S$ be an infinite simple amenable bi-orderable group, as in \cite[Corollary~3.5]{GKO}, and choose $1\not= g\in S$. Since $S=\langle g\rangle^S=S'$, we may write $g$ as a product of commutators of words in conjugates of $g$ and their inverses. In other words, there exist $x_1,\ldots,x_m\in S$ such that
\[
   g\in\langle g^{x_1},\ldots,g^{x_m}\rangle'.
\]
Set $G:=\langle g,x_1,\ldots,x_m\rangle$ and $N:=\langle g\rangle^G$. Then $G$ is finitely generated and amenable. Furthermore, since all $g^{x_i}$ belong to $N$ we have $g\in N'$ and therefore $gN'=1$. 

The bi-invariant order on $S$ restricts to $G$. Since $g\not= 1$, we may assume that $g>1$. Then $1<g<g^2<\cdots$, so $g$ has infinite order. Moreover, conjugation preserves the order, so every conjugate of $g$ is greater than $1$, as is every nonempty product of such conjugates. Hence $g\notin\Tg(G)$.
\end{example}

\begin{proposition}\label{prop:finite-index}
Let $G$ be a finitely generated amenable group and let $g\in G$. Suppose that $\langle g \rangle^G$ has finite index in $G$. Then $g\in \Tg(G)$ if and only if $gG'$ has finite order in $G/G'$.
\end{proposition}

\begin{proof} Set $N=\langle g\rangle^G$ and $D=G/N'$. Since $N$ has finite index in $G$, it is finitely generated, and it is amenable by \cref{lemma: subgroup amenable}. \cref{thm:A} therefore gives $g\in \Tg(G)$ if and only if $gN'\in \Tg(D)$. The group $D$ is finitely generated and virtually abelian, since $N/N'$ is abelian and has finite index in $D$. By \cref{thm:bastos}, $gN'\in \Tg(D)$ if and only if $gN'$ in $D/D'$ has finite order. Since $N'\leq G'$, the natural isomorphism $D/D'\cong G/G'$ sends $(gN')D'$ to $gG'$.
\end{proof}

\theoremB*
\begin{proof}
Suppose first that $G$ is abelian. Then $G\cong\Z^r\times F$ with $F$ finite. The torsion subgroup $F$ is normal and has infinite index, so $F=1$; and if $r\geq 2$, then $\Z\times\{0\}^{r-1}$ is a nontrivial normal subgroup of infinite index. Hence $G\cong\Z$.
Suppose now that $G$ is nonabelian. Then $G'$ is a nontrivial normal subgroup of $G$, so $G/G'$ is finite. Take $1\not= g\in G$. Then $\langle g\rangle^G$ is also a nontrivial normal subgroup of $G$ and hence has finite index. Since $gG'$ has finite order in $G/G'$, \cref{prop:finite-index} gives $g\in\Tg(G)$. As $1\in\Tg(G)$ as well, $G$ is a generalized torsion group.
\end{proof}

\section{Generalized torsion in amenable branch groups}\label{sec:amenable branch}

In this section we apply \cref{thm:A} to branch groups. The key is \cref{lem: Alejandra}: for a normal subgroup $N$ of a finite-index subgroup $H$ of a branch group, it provides a virtually abelian quotient of $H$ in which $N$ has image $N/N'$. Combined with the theorem of Bastos and Mendon\c{c}a, this lets us verify the hypothesis of \cref{thm:A} for every element of $\Ig(H)$.

\theoremC*
\begin{proof}
Fix a finite-index subgroup $H\leq G$. From \cref{Lemma. Gen.Tor. in Group hom.} we have $\Tg(H)\subseteq \Ig(H)$.

Conversely, let $g\in \Ig(H)$ and set $N=\langle g\rangle^H$. By \cref{lem: Alejandra}, $N$ is finitely generated and there exists $K\trianglelefteq H$ such that $N\cap K=N'$ and $H/K$ is virtually abelian. Moreover, since $N$ is a subgroup of the amenable group $G$, $N$ is amenable by \cref{lemma: subgroup amenable}.

Since $H$ has finite index and $G$ is finitely generated, $H$ and therefore $H/K$ is finitely generated. Applying \cref{thm:bastos} to $gK\in \Ig(H/K)$, we have that there exist $h_1,\ldots,h_r\in H$, with $r\geq 1$, such that 
\[
g^{h_1}\cdots g^{h_r}\in K.
\]
Since each factor $g^{h_i}$ belongs to $N$, its product belongs to $K\cap N=N'$. Consequently, $gN'\in \Tg(H/N')$. Since $N$ is finitely generated and amenable, \cref{thm:A} implies that $g\in \Tg(H)$, as required.

The equality also shows that $\Tg(H)$ is characteristic in $H$. As $H/H'$ is finitely generated and abelian, $\Ig(H)=H$ if and only if $H/H'$ is finite. If $G$ is just-infinite, take $N=H$ in \cref{lem: Alejandra}(ii). It gives precisely this finiteness for each finite-index $H\leq G$.
\end{proof}

Taking $H=G$ in \cref{thm:C}, we obtain the following description of the generalized torsion elements of $G$ itself.

\begin{corollary}\label{cor:branch-G}
Let $G$ be a finitely generated amenable branch group. Then
\[
\Tg(G)=\Ig(G)=\{g\in G\mid g^m\in G'\text{ for some }m\geq1\}.
\]
In particular, $\Tg(G)$ is a characteristic subgroup of $G$, and $G$ is a generalized torsion group if and only if $G/G'$ is finite.
\end{corollary}

In the case $H=G$, \cref{lem: Alejandra} can be avoided. If $1\neq g\in\Ig(G)$ and $N=\langle g\rangle^G$, then $N'\neq 1$ by \cref{lem:rigid-not-virtually-soluble}, so $G/N'$ is virtually abelian by \cref{thm:branch-normal-subgroups}. Since $N'\leq G'$, the abelianization of $G/N'$ is isomorphic to $G/G'$, and \cref{thm:bastos} together with \cref{thm:A} gives $g\in\Tg(G)$.

For background on non-periodic GGS-groups, see \cite{FGN,FGU}. The following corollary follows from \cref{thm:C} and \cite[Theorem~D]{FGU}.
\begin{corollary}\label{GGS_question}
Let $p$ be an odd prime and let $G$ be the GGS-group with defining vector $\mathbf e=(1,\stackrel{p-2}{\ldots},1,\lambda)$, where $\lambda\not\in\{1,2\}$. Then $G'$ is an infinite, finitely generated, torsion-free group, and every subgroup of finite index in $G'$ is a generalized torsion group.
\end{corollary}

For $G'$ itself, one can in fact say more. In~\cite[Theorem~A]{BGNT}, the first and second authors, together with Bastos and Tortora, prove by different methods that, for every GGS-group $G$ with non-symmetric defining vector and every $g\in G$, the identity is a product of $p^2$ conjugates of $g$ by elements of $G'$. In particular, both $G$ and $G'$ are generalized torsion groups of generalized exponent at most $p^2$.

\cref{thm:C} gives $\Tg(G)=\Ig(G)$ for every finitely generated amenable branch group $G$. This raises the following question.
\begin{question}
Let $G$ be a finitely generated branch group. Is every element of $G'$ a generalized torsion element of $G$?
\end{question}

Equivalently, does the equality $\Tg(G)=\Ig(G)$ still hold if we drop the amenability assumption on $G$?  Indeed, if $g\in \Ig(G)$, then $g^n\in G'$ for some $n\geq 1$, and a generalized torsion relation for $g^n$ extends to one for $g$.

For $g\in G'$, we write $\scl_G(g)$ for the stable commutator length of $g$ in $G$. For background, see \cite[Section~2.1]{Calegari}. 
Schesler asks whether there exists a finitely generated branch group $G$ with $\scl_G(g)>0$ for some $g\in G'$ \cite[Problem~2.3]{Schesler}. Such a group would give a negative answer to our question. Indeed, for sufficiently large $n$ we have
\[
   \scl_G(g^n)=n\scl_G(g)> \tfrac12.
\]
Then $g^n\in G'$, but $g^n$ cannot be a generalized torsion element by \cite[Theorem~2.4]{IMT19}; see also \cite[Proposition~3]{Ito}, where it is observed that every element of a generalized torsion group has vanishing stable commutator length.

\begin{lemma}\label{Lemma:Down up}
Let $H\leq G$ be a finitely generated subgroup of finite index. If $\Tg(H)=\Ig(H)$ then $\Tg(G)=\Ig(G)$.
\end{lemma}
\begin{proof}
Let $N$ be the normal core of $H$ in $G$. Observe that $\Ig(N)$ is characteristic in $N\trianglelefteq G$, so it is normal in $G$. Also, $N$ has finite index in $H$, so $N/\Ig(N)$ is finitely generated and torsion-free abelian. Thus $D:=G/\Ig(N)$ is finitely generated and virtually abelian.

Let $g\in\Ig(G)$. Its image in $D$ belongs to $\Ig(D)=\Tg(D)$ by \cref{thm:bastos}. Therefore, there exist $x_1,\ldots,x_r\in G$ such that
\[
w=g^{x_1}\cdots g^{x_r}\in\Ig(N).
\]
Since $\Ig(N)\subseteq\Ig(H)$ and, by hypothesis, $\Ig(H)=\Tg(H)$, there exist $y_1,\ldots,y_s\in H$ such that
\[
w^{y_1}\cdots w^{y_s}=(g^{x_1}\cdots g^{x_r})^{y_1}\cdots(g^{x_1}\cdots g^{x_r})^{y_s}=1,
\]
which proves that $g\in\Tg(G)$.
\end{proof}

\theoremJI*
\begin{proof}
Suppose first that $G$ is virtually abelian. Then $G$ contains a free abelian subgroup $A$ of rank $r\geq 1$ and finite index. Therefore $\Tg(A)=\{1\}$, so $A$ is a subgroup
of finite index in $G$ which is not a generalized torsion group.

Conversely, suppose that $G$ is not virtually abelian, and let $H$ be a subgroup of finite index in $G$. If $G$ is branch, then $\Tg(H)=H$ by \cref{thm:C}. Otherwise, by the trichotomy of just-infinite groups \cite[Theorem~5.6]{BGS}, $G$ has a finite-index subgroup $N\cong L^d$, where $L$ is an infinite simple group or a hereditarily just-infinite group.

Write $K_i=H\cap L_i$ where $L_i$  is the $i$th direct factor of $N$. Since $N$ has finite index in $G$, it is finitely generated, and so is each $L_i$. Moreover,
\[
   [L_i:K_i]=[L_i:H\cap L_i]\leq [G:H]<\infty.
\]
Thus $K_i$ is finitely generated. It is also amenable as it is a subgroup of $G$.

We claim that each $K_i$ is just-infinite. If $L_i$ is infinite simple, then it has no proper subgroup of finite index, so $K_i=L_i$ is just-infinite. If $L_i$ is hereditarily just-infinite, then $K_i$ is just-infinite by definition, since it has finite index in $L_i$.

If some $K_i$ is cyclic, then $L_i$ would be virtually cyclic and since all $L_i$ are isomorphic, each would contain a cyclic subgroup of finite index. The product of all these cyclic subgroups would be abelian and of finite index in $N$, and so in $G$. Therefore $G$ would be virtually abelian which is a contradiction.  Thus each $K_i$ is noncyclic. By \cref{thm:B} it follows that $\Tg(K_i)=K_i$.

Write $K=K_1\times \cdots\times K_d$. Then by \cref{lem:Tg-and-Ig-direct-product} $K$ is a generalized torsion group. Finally, since $K$ is finitely generated and has finite index
in $H$, it follows from \cref{Lemma:Down up} that $\Tg(H)=H$.
\end{proof}

\theoremD*
\begin{proof}
Let $G=G_1\times\cdots\times G_k$ be a group abstractly commensurable with $\Gamma$, where each $G_i$ is a finitely generated amenable branch group. Let $H\leq G$ have finite index and define $H_i=H\cap G_i$ for all $i\in\{1,\ldots,k\}$. Since $H_i$ has finite index in $G_i$, \cref{thm:C} gives $\Tg(H_i)=\Ig(H_i)$. By \cref{lem:Tg-and-Ig-direct-product},
\[
\Tg(H_1\times\cdots\times H_k)=\Ig(H_1\times\cdots\times H_k).
\]
Moreover, $H_1\times\cdots\times H_k$ has finite index in $G$, so it is finitely generated and has finite index in $H$. Thus, by \cref{Lemma:Down up}, we have $\Tg(H)=\Ig(H)$. This holds for every finite-index subgroup $H$ of $G$.

By hypothesis, there is an isomorphism $\varphi:\Gamma_0\to H$, where $\Gamma_0$ and $H$ have finite index in $\Gamma$ and $G$, respectively. By the preceding paragraph, $\Tg(H)=\Ig(H)$. Both sets are defined in purely group-theoretic terms, so they are preserved by isomorphisms, and therefore $\Tg(\Gamma_0)=\Ig(\Gamma_0)$. Since $H$ has finite index in the finitely generated group $G$, both $H$ and $\Gamma_0$ are finitely generated. Applying \cref{Lemma:Down up} to $\Gamma_0\leq\Gamma$, we conclude that $\Tg(\Gamma)=\Ig(\Gamma)$.

Finally, since $\Gamma_0$ is finitely generated and has finite index in $\Gamma$, the group $\Gamma$ is finitely generated. Thus $\Gamma/\Gamma'$ is a finitely generated abelian group, so it is torsion if and only if it is finite. By the equality just proved, $\Gamma$ is a generalized torsion group if and only if its abelianization is finite.
\end{proof}


\begin{thebibliography}{99}
\bibitem{BGNT}
R.~Bastos, M.~E.~Garciarena, M.~Noce, and A.~Tortora,
\emph{Generalized torsion elements and generalized exponent in non-symmetric GGS-groups}, in preparation.

\bibitem{BM25}
R.~Bastos and L.~Mendon\c{c}a,
\emph{Generalized torsion elements in infinite groups},
Proc. Amer. Math. Soc. \textbf{153} (2025), 5171--5181.
\href{https://doi.org/10.1090/proc/17454}
{doi:10.1090/proc/17454}.

\bibitem{BSS24}
R.~Bastos, C.~Schneider and D.~Silveira,
\emph{Generalized torsion elements in groups},
Arch. Math. \textbf{122} (2024), 121--131.
\href{https://doi.org/10.1007/s00013-023-01931-5}
{doi:10.1007/s00013-023-01931-5}.

\bibitem{CSC02}
F.~Cabello S\'anchez and J.~M.~F.~Castillo,
\emph{Banach space techniques underpinning a theory for nearly additive mappings},
Dissertationes Math. \textbf{404} (2002), 1--73.
\href{https://doi.org/10.4064/dm404-0-1}
{doi:10.4064/dm404-0-1}.

\bibitem{CLB23}
P.-E.~Caprace and A.~Le Boudec,
with an appendix by D.~Francoeur,
\emph{Commensurated subgroups and micro-supported actions},
J. Eur. Math. Soc. \textbf{25} (2023), 2251--2294.
\href{https://doi.org/10.4171/JEMS/1236}
{doi:10.4171/JEMS/1236}.

\bibitem{CR16}
A.~Clay and D.~Rolfsen,
\emph{Ordered groups and topology},
Grad. Stud. Math. \textbf{176},
American Mathematical Society, Providence, RI, 2016.

\bibitem{GW14}
A.~Garrido and J.~S.~Wilson,
\emph{On subgroups of finite index in branch groups},
J. Algebra \textbf{397} (2014), 32--38.
\href{https://doi.org/10.1016/j.jalgebra.2013.08.025}
{doi:10.1016/j.jalgebra.2013.08.025}.

\bibitem{IMT19}
T.~Ito, K.~Motegi, and M.~Teragaito,
\emph{Generalized torsion and decomposition of $3$-manifolds},
Proc. Amer. Math. Soc. \textbf{147} (2019), 4999--5008.
\href{https://doi.org/10.1090/proc/14581}{doi:10.1090/proc/14581}.

\bibitem{Jus22}
K.~Juschenko,
\emph{Amenability of discrete groups by examples},
Math. Surveys Monogr. \textbf{266},
American Mathematical Society, Providence, RI, 2022.

\bibitem{MT17}
K.~Motegi and M.~Teragaito,
\emph{Generalized torsion elements and bi-orderability of $3$-manifold groups},
Canad. Math. Bull. \textbf{60} (2017), 830--844.

\bibitem{MR77}
R.~B.~Mura and A.~Rhemtulla,
\emph{Orderable groups},
Lecture Notes in Pure and Appl. Math. \textbf{27},
Marcel Dekker, New York, 1977.

\bibitem{vN29}
J.~von Neumann,
\emph{Zur allgemeinen Theorie des Masses},
Fund. Math. \textbf{13} (1929), 73--116.

\bibitem{NR16}
G.~Naylor and D.~Rolfsen,
\emph{Generalized torsion in knot groups},
Canad. Math. Bull. \textbf{59} (2016), 182--189.
\href{https://doi.org/10.4153/CMB-2015-004-4}
{doi:10.4153/CMB-2015-004-4}.

\bibitem{CC25}
T.~W.~Cai and A.~Clay, \emph{Generalized torsion in amalgams},
Preprint (2025), \href{https://arxiv.org/abs/2504.08084}{arXiv:2504.08084}.

\bibitem{Kourovka}
V. D. Mazurov and E. I. Khukhro (eds.),
\emph{Unsolved Problems in Group Theory. The Kourovka Notebook},
20th ed., Sobolev Institute of Mathematics, Novosibirsk, 2022, arXiv:1401.0300.

\bibitem{FGN}
G.~A. Fern\'andez-Alcober, M.~E. Garciarena, and M. Noce,
On the lower central series of a large family of non-periodic GGS-groups,
Trans. Amer. Math. Soc., to appear, arXiv:2410.07371.

\bibitem{FGU}
G.~A. Fern\'andez-Alcober, A. Garrido, and J. Uria-Albizuri,
On the congruence subgroup property for GGS-groups,
Proc. Amer. Math. Soc. \textbf{145} (2017), 3311--3322.
doi:10.1090/proc/13499.

\bibitem{Schesler}
E. Schesler,
\emph{Some problems in geometric group theory},
\url{https://eduardschesler.de/Questions___homepage.pdf}.

\bibitem{Calegari}
D. Calegari, \emph{scl}, MSJ Memoirs, vol.~20,
Mathematical Society of Japan, 2009.

\bibitem{BGS}
L. Bartholdi, R. I. Grigorchuk, and Z. \v{S}uni\'{c},
\emph{Branch groups}, in \emph{Handbook of Algebra}, Vol.~3,
North-Holland, Amsterdam, 2003, pp.~989--1112.

\bibitem{GKO}
R.~Grigorchuk, R.~Kravchenko and A.~Yu.~Olshanskii,
\emph{Constructions of torsion-free countable, amenable, weakly mixing groups},
Enseign. Math. (2) \textbf{61} (2015), no.~3/4, 321--342.

\bibitem{Ito}
T.~Ito,
\emph{On a group whose generalized torsion elements are torsion elements},
Comm. Algebra, to appear, arXiv:2303.05726.

\bibitem{JM13}
K.~Juschenko and N.~Monod,
\emph{Cantor systems, piecewise translations and simple amenable groups},
Ann. of Math. (2) \textbf{178} (2013), 775--787.

\bibitem{EP00}
Y.~Eliashberg and L.~Polterovich,
\emph{Partially ordered groups and geometry of contact transformations},
Geom. Funct. Anal. \textbf{10} (2000), 1448--1476.

\bibitem{WM06}
D.~Witte Morris,
\emph{Amenable groups that act on the line},
Algebr. Geom. Topol. \textbf{6} (2006), 2509--2518.

\end{thebibliography}
\end{document}